\documentclass[11pt,letterpaper]{article}
\usepackage[T1]{fontenc}
\usepackage{lmodern,amsmath,amssymb,amsthm,booktabs}
\usepackage[margin=1in,headheight=14pt,headsep=15pt,footskip=26pt]{geometry}
\usepackage{xcolor,upquote}
\definecolor{ink}{HTML}{174D65}
\usepackage[colorlinks=true,allcolors=ink]{hyperref}
\hypersetup{pdftitle={Five-cell patterns in relabelled ring multiplication tables},pdfauthor={Manny Villegas}}
\newtheorem{theorem}{Theorem}
\newtheorem{lemma}[theorem]{Lemma}
\newtheorem{corollary}[theorem]{Corollary}
\newcommand{\F}{\mathbb F}
\newcommand{\Z}{\mathbb Z}
\newcommand{\ann}{\operatorname{Ann}}
\newcommand{\pat}{\mathcal P}
\newcommand{\zd}{\mathrm Z}
\newcommand{\dash}{\cdot}
\newcommand{\sect}[1]{\section{#1}}
\makeatletter
\def\ps@note{\def\@oddhead{\small\textsc{Manny Villegas}\hfil
   \textit{Five-cell patterns in ring multiplication tables}}
   \let\@evenhead\@oddhead
   \def\@oddfoot{\hfil\small\thepage\hfil}\let\@evenfoot\@oddfoot}
\makeatother
\begin{document}
\thispagestyle{plain}
\begin{center}
{\LARGE\bfseries Five-cell patterns in relabelled\\[3pt] ring multiplication tables\par}
\vspace{10pt}
{\large Manny Villegas\par}
\smallskip
{\small 15 December 2026}
\end{center}
\begin{abstract}
Suppose that the row, column and symbol labels of a multiplication table
have been permuted independently. How few entries can certify which of two
given tables was used? For $\Z/p^2\Z$ and $\F_p\times\F_p$ the minimum in
either direction is five for every odd prime $p$, and four for $p=2$.
We give a hand proof. More generally, every pattern on four cells occurs
in every commutative ring with identity, a nonzero zero divisor and no
additive $2$-torsion. Two five-cell tests detect a nonzero nilpotent and
a nonzero product of zero divisors, respectively. A separate computer-assisted
classification leaves just five exceptional patterns up to symmetry and
gives exactly six possible sets of five-cell patterns for these rings.
\end{abstract}

\sect{The identification problem}
A \emph{pattern} is a partial array with no empty rows or columns.
It \emph{occurs} in a ring $R$ if there are injections $\rho,\kappa,\sigma$
from its rows, columns and symbols, respectively, into $R$ such that
\[
                 \rho(i)\kappa(j)=\sigma(P_{ij})
                 \qquad\text{at each filled cell }(i,j).
\]
The three maps are independent. Repetitions in a row or column are
allowed. Blank cells impose no constraints. For finite tables of the same
order, each injection extends to a bijection. Thus a pattern that occurs
in just one of two candidate tables certifies its source under the promise
that one of the two was used. Its size counts filled cells. Finding those
cells by querying an unknown table is a separate problem.

Let $\pat_k(R)$ denote the set of patterns of size $k$ occurring in $R$,
up to independent relabelling. Write $m(R,S)$ for the least $k$ with
$\pat_k(R)\setminus\pat_k(S)\ne\varnothing$, or $\infty$ if there is none.

\begin{theorem}\label{main}
For a prime $p$, let $R_p=\Z/p^2\Z$ and $S_p=\F_p\times\F_p$. Then
\[
 m(R_p,S_p)=m(S_p,R_p)=
 \begin{cases}5& p\text{ odd},\\4& p=2.\end{cases}
\]
\end{theorem}

\noindent
Wanless and Webb \cite{WW} use the same three injections for embeddings
of partial Latin squares in group tables. Their Latin condition excludes
the repeated symbols used here. Dietrich and Wanless \cite{DW} compare
embeddability in finite and infinite groups. Other nearby questions
concern determining a group from a partially filled table \cite{CC}
and recovering an entire operation by queries \cite{ZMR}. Here the
unknown labels can hide even the fact that a row and a column stand for
the same element.

\newpage
\sect{Two tests for zero divisors}
Throughout, rings are commutative with $1\ne0$. Write $\zd(R)$ for the
zero divisors, including $0$. We say $2$ is \emph{regular} if $2x=0$
implies $x=0$. Call $R$ \emph{reduced} if it has no nonzero nilpotent.
In a product of two zero divisors we allow the factors to coincide.

In the arrays below $X\ne Y$. Dots mark blanks. Different letters
on the same axis denote distinct labels. We freely use these labels
for their images under an embedding.
\[
 A=\begin{array}{c|ccc}
     &z&c&b\\\hline a&X&X&Y\\r&X&Y&\dash
 \end{array}
 \qquad
 B_1=\begin{array}{c|ccc}
     &z&c&b\\\hline a&X&Y&X\\d&X&Y&\dash
 \end{array}
 \qquad
 B_2=\begin{array}{c|ccc}
     &z&c&b\\\hline a&X&Y&X\\d&X&\dash&\dash\\f&\dash&Y&\dash
 \end{array}
\]
Transposition preserves occurrence by commutativity. The three arrays
are inequivalent, even allowing transposition. In $A$ the repeated
symbol in the longer row occupies both columns of height two. In $B_1$
it occupies just one of them, and $B_2$ has three rows.

\begin{lemma}\label{tests}
The pattern $A$ occurs precisely when $R$ is nonreduced. The pattern
$B_1$ occurs precisely when some two zero divisors have nonzero product.
The same criterion holds for $B_2$.
\end{lemma}
\begin{proof}
In $A$ the difference of the output elements satisfies
\[
     0\ne Y-X=r(c-z)=a(b-z),\qquad a(c-z)=0.
\]
Multiplying the two expressions gives $(Y-X)^2=0$. Conversely the last
nonzero power of a nonzero nilpotent gives $t\ne0$ with $t^2=0$.
Use $a=c=t$, $r=b=1$ and $z=0$. Then $X=0$ and $Y=t$.

In either $B$ pattern we have $a(z-b)=0$, $(d-a)z=0$ and
$(f-a)c=0$, where $f=d$ in $B_1$. Thus $a,z,c$ are zero divisors.
At least one of $az$ and $ac$ is nonzero because they differ.
Conversely take $a,c\in\zd(R)$ with $ac\ne0$. Choose
$0\ne b\in\ann(a)$ and $0\ne w\in\ann(c)$, where
$\ann(x)=\{s\in R:sx=0\}$. Put $z=0$ and $f=a+w$.
Then $b\ne c$. Take $d=f$ for $B_1$, and $d=0$ for $B_2$.
Indeed $fc=ac\ne0$, so $a,f$ are nonzero, and $w\ne0$ separates them.
\end{proof}

\noindent
In $R_p$ all zero divisors are multiples of $p$, and $p$ is a nonzero
square-zero element. In $S_p$ the element $(1,0)$ is a nonzero
idempotent zero divisor and the ring is reduced. This proves both
upper bounds of five. For example, at $p=11$ rows $11,1$ and columns
$0,11,1$ give $A$ modulo $121$. Rows $(1,0),(1,1)$ and columns
$(0,0),(1,0),(0,1)$ give $B_1$ over the product.

The ring properties themselves are classical. Rompke \cite[Remark 2]{Rompke}
and Johnson and McMorris \cite{JM} relate reducedness to separativity
of the multiplicative semigroup. The equivalent condition
$x^2=xy=y^2\Rightarrow x=y$ uses a common labelling of the two input
axes. Products of zero divisors also appear in the complete-graph
criterion of Anderson and Livingston \cite[Theorem 2.8]{AL}.
The arrays require neither shared input labels nor a named zero.

\newpage
\sect{Four cells always fit}
\begin{lemma}\label{lower}
If $R$ has a nonzero zero divisor and $2$ is regular, every pattern
of at most four cells occurs in $R$.
\end{lemma}
\begin{proof}
It suffices to treat four cells, since we can add fresh rows and
columns to a smaller pattern. Choose $a,h\ne0$ with $ah=0$.
In a nonreduced ring take $a=h=t$
with $t^2=0$. Set $u=1+h$, changing the sign of $h$ if needed so that
$u\ne\pm a$. Indeed, $1+h$ and $1-h$ are distinct even up to sign.
In the square-zero case $1+t$ is a unit, so no change is needed.
Since $au=a$, we have $u\notin\{0,-1,h,-h\}$, and $u\ne1$.
Thus $0,\pm1,\pm a,\pm u$ are distinct.

Regard the filled cells as edges between rows and columns.
If one vertex has degree four, use row $0$ for a constant word and row
$1$ for four different symbols. Otherwise use row $a$. Each of
$0,a,-a$ has three distinct preimages, obtained by adding $0,h,-h$
to $0,1,-1$, respectively. For a vertex of degree three, put the
remaining cell in row $0$ and give its symbol value $0$. Use row $1$
for three distinct symbols, or row $a$ for at most two, assigning
symbols consistently. The extra cell can use the prescribed column
or a fresh one. We may transpose throughout.

With maximum degree two, each component is a path or an even cycle.
The possibilities are a square, a four-edge path, paths of lengths
$3+1$, $2+2$ (two orientations), $2+1+1$, or four single edges.
The seven column headings below give their row and column words.
Digits in a word name classes in order of first appearance. Each entry
lists the row choices followed by the column choices, indexed from zero in
\[
       (0,1,-1,a,-a)\qquad\text{and}\qquad(0,1,-1,h,-h,u).
\]
For instance, $0315$ for the square takes rows $0,a$ and columns $1,u$,
giving $0,0,a,a$. Superscript $\mathsf T$ transposes the result.
\begin{center}
\small
\setlength{\tabcolsep}{6pt}
\renewcommand{\arraystretch}{1.02}
\begin{tabular}{c*{7}{c}}
\toprule
Output & \shortstack{1122\\1212} & \shortstack{1122\\1213} & \shortstack{1122\\1234} & \shortstack{1123\\1213} & \shortstack{1123\\1233} & \shortstack{1123\\1234} & \shortstack{1234\\1234} \\
\midrule
1111 & 0303 & 03013 & 030134 & 013013 & 012120 & 0131203 & 01341034 \\
1112 & 0101 & 01012 & 011205 & 012012 & 301031 & 0121205 & 01321032 \\
1121 & 0110 & 01120 & 011250 & 012120 & 304152 & 0121250 & 01231023 \\
1122 & 0315 & 03105 & 030215 & 012102 & 301150 & 0120312 & 01341025 \\
1123 & 0112 & 01102 & 010125 & 012105 & 012012 & 0120125 & 01231025 \\
1211 & 1001 & 10012 & 100123 & 103013 & 103013 & 1030123 & 01231203 \\
1212 & $0315^{\mathsf{T}}$ & 12012 & 340132 & 102012 & 102012 & 1020132 & 01320132 \\
1213 & 1201 & 12015 & 121025 & 102015 & 102015 & 1020125 & 01231205 \\
1221 & 1212 & 34215 & 340123 & 102102 & 102102 & 1021032 & 01230123 \\
1222 & 1010 & 10102 & 101023 & 103103 & 103103 & 1031023 & 10231203 \\
1223 & $\ast$ & 12120 & 120125 & 102105 & 102105 & 1021025 & 01230125 \\
1231 & $\ast$ & 12102 & 121052 & 102152 & 102152 & 1021502 & 01230153 \\
1232 & 1210 & 12512 & 120152 & 102512 & 102512 & 1025102 & 01320152 \\
1233 & 1012 & 10120 & 101203 & 102120 & 102120 & 1021230 & 01340125 \\
1234 & 1215 & 12105 & 120512 & 102125 & 102125 & 1021205 & 01230152 \\
\bottomrule
\end{tabular}
\end{center}
\noindent
The entries use only products fixed by $ah=0$, $au=a$ and the signs
of $0,1,a,u$. For the two stars one diagonal is constant and the other
has two different symbols, both distinct from that constant. In a
reduced ring use rows and columns $a,h$. Then $a^2,h^2$ are nonzero
and unequal, since equality would imply $a^3=0$. Otherwise use $1,u$ on
both axes, giving $1,1+t,1+2t$ as the three values. Reverse the columns
for the other diagonal.
\end{proof}

\newpage
\begin{proof}[Proof of Theorem~\ref{main}]
For odd $p$, Lemmas~\ref{tests} and~\ref{lower} give both bounds.
More generally, they give the same result for any pair of rings as in
Lemma~\ref{lower} with one reduced and all products of zero divisors
zero in the other. A nonzero zero divisor in the reduced ring has
nonzero square, and one in the other ring has square zero.

For $p=2$, the rows and columns $1,3$ give a checkerboard of two
symbols modulo $4$. In a bit coordinate on which the symbols differ,
two opposite ones would force all four input bits to equal one.
This excludes the checkerboard in $S_2$. Conversely, rows $(1,1),(0,1)$
and columns $(1,1),(1,0)$ give four distinct symbols in $S_2$.
Such a rectangle modulo $4$ would have exactly two odd entries, so one
axis would have both labels odd and the other just one. The even label
on that axis gives equal products with the two odd labels.

For completeness we give all three-cell constructions. Choose
$a,h\ne0$ with $ah=0$ and put $u=1+h$. Thus $au=a$ and
$u\notin\{0,1\}$. On a single row the columns $0,h,1$ give the
three possible multiplicity types by taking the row to be $0,a,1$,
respectively. For the remaining supports use the assignments below.
Each pair lists rows and columns in order. A dash marks a case
equivalent by symmetry to one already given.
\begin{center}\small
\begin{tabular}{lcccc}
\toprule
Row and column words & $111$ & $112$ & $121$ & $123$\\\midrule
$112,\ 121$ & $(01,01)$ & $(01,10)$ & --- & $(10,1a)$\\
$112,\ 123$ & $(01,1a0)$ & $(01,0a1)$ & $(10,01a)$ & $(10,1a0)$\\
$123,\ 123$ & $(01a,10h)$ & $(01a,a01)$ & --- & $(01a,01u)$\\
\bottomrule
\end{tabular}
\end{center}
\noindent
For the first support the additional word $122$ uses $(10,10)$.
Permuting leaves, permuting isolated edges and transposing exhaust
the other words. This proves the lower bound of four.
\end{proof}

\sect{All patterns on five cells}
We now classify patterns under independent relabelling, reordering the
observations and transposition. Besides $A,B_1,B_2$, consider two
one-row arrays
\[
             U=(X,X,X,X,Y),\qquad V=(X,X,Y,Z,W),
\]
with different letters denoting different symbols.

\begin{theorem}[Computer-assisted]\label{class}
Let $R$ have a nonzero zero divisor and let $2$ be regular.
Every five-cell pattern occurs in $R$ except possibly the five
displayed types. Their exact conditions for occurrence are as follows.
\begin{center}
\begin{tabular}{ll}
\toprule
Type & Necessary and sufficient condition\\\midrule
$A$ & $R$ has a nonzero nilpotent.\\
$B_1,B_2$ & Some $a,c\in\zd(R)$ satisfy $ac\ne0$.\\
$U$ & Some $0\ne a\in\zd(R)$ satisfies $|\ann(a)|\ge4$.\\
$V$ & Some $0\ne a\in\zd(R)$ satisfies $|aR|\ge4$.\\
\bottomrule
\end{tabular}
\end{center}
\end{theorem}

\newpage
\begin{proof}[Proof of Theorem~\ref{class}]
Lemma~\ref{tests} handles $A,B_1,B_2$. For either one-row type, a
repetition forces the row label $a$ to be a zero divisor, and the
unequal entries force $a\ne0$. The image of multiplication by $a$
is $aR$, and each nonempty fibre is a coset of $\ann(a)$.
This proves both criteria, including sufficiency.

\smallskip
\noindent\textit{Two finite sets of inputs.}
It remains to exhibit every other pattern. In both cases take pairs
$(i,j)\in D=\{-1,0,1\}^2$. We use the following evaluations and
record products first as pairs of ordinary integers.
\begin{center}
\begin{tabular}{llll}
\toprule
Case & Input & Product pair for $(i,j),(k,l)$ & Value of pair $(m,n)$\\
\midrule
Nonreduced & $i+jt$ & $(ik,il+jk)$ & $m+nt$\\
Reduced & $ix+jy$ & $(ik,jl)$ & $mx^2+ny^2$\\
\bottomrule
\end{tabular}
\end{center}
\noindent
Here $t\ne0$, $t^2=0$ in the first case, and $x,y\ne0$, $xy=0$
in the second. In the first case suppose $m+nt=0$. If $m\ne0$
is a signed power of two, squaring $m=-nt$ contradicts regularity
of $2$. If $m=0$ and $n$ is a signed power of two, then $nt\ne0$.
Thus two pairs are separated whenever the first nonzero coordinate
of their difference is a signed power of two, including $\pm1$.

In the reduced case a relation $mx^s+ny^s=0$ with $s=1$ or $2$
implies $mx^{s+1}=ny^{s+1}=0$ by multiplication by $x$ and $y$.
All those powers of $x,y$ are nonzero. A signed power of two in
either coordinate therefore suffices for separation. In particular,
the nine inputs are distinct in each case. For products the first
coordinate lies in $[-1,1]$ and the second in $[-2,2]$. For two
unequal product pairs the only difference we ever need to reject
has first coordinate zero and second coordinate $\pm3$.

\smallskip
\noindent\textit{Finite verification.}
Number the five observations. Replace row labels by $0,1,\ldots$ in
order of first use and do the same independently for columns and
symbols. There are $52$ such words for each role. Of the $52^2$
row and column pairs, $1\,153$ have five distinct addresses.
Taking the lexicographically least pair over all orderings and both
axis choices leaves $20$ supports. Retain all $52$ symbol words for
each support, allowing some duplicates under symmetry.

Appendix~A gives the complete search. It omits $U,V$ in both cases,
$B_1,B_2$ in the nonreduced case and $A$ in the reduced case.
For each remaining triple it assigns unused inputs within each axis,
requires identical pairs for equal symbols and applies the separation
test for unequal ones. Every branch counted as a success has all five
products assigned. The $20\cdot52$ trials per case give $1\,021$
and $1\,023$ successful assignments, respectively, and no failures.
The omitted types were decided algebraically. This proves the claim.
\end{proof}

\paragraph{A sample construction.}
Consider the three words $(00011,01201,01212)$. In the nonreduced
case take rows $1,t$ and columns $1,t,0$. In the reduced case take
rows $x+y,-y$ and columns $x-y,y,-y$. These choices give
\[
\begin{array}{ccc}1&t&0\\t&0&\dash\end{array}
\qquad\text{and}\qquad
\begin{array}{ccc}x^2-y^2&y^2&-y^2\\y^2&-y^2&\dash\end{array}.
\]
In the second array the last two values of the first row differ by
$2y^2\ne0$. Multiplication by $x$ separates the first value from both
others, since $x^3\ne0$. Each assignment thus realizes the same
symbol word, even if $3=0$ in the ring.

\newpage
\sect{Six possible sets of patterns}
\begin{corollary}\label{six}
Under the hypotheses of Theorem~\ref{class}, the table below lists all
possibilities. Counts refer to ordered profiles with labels normalised
within each role. In the table $Z=\zd(R)$ and $Z^2$ denotes the set
of products of two members of $Z$. When $Z^2=\{0\}$ put $K=R/Z$.
\end{corollary}
\begin{center}\small
\begin{tabular}{llrl}
\toprule
Ring & Missing types & Profiles & Example\\
\midrule
Reduced, order $9$ & $A,U,V$ & $59\,686$ & $\F_3\times\F_3$\\
Reduced, order $>9$ & $A$ & $59\,716$ & $\F_5\times\F_5$\\
$Z^2=\{0\}$, order $9$ & $B_1,B_2,U,V$ & $59\,446$ & $\Z/9\Z$\\
$Z^2=\{0\}$, order $>9$, $|K|=3$ & $B_1,B_2,V$ & $59\,456$ & $\F_3[x,y]/(x,y)^2$\\
$Z^2=\{0\}$, $|K|>3$ & $B_1,B_2$ & $59\,476$ & $\Z/25\Z$\\
Nonreduced, $Z^2\ne\{0\}$ & none & $59\,956$ & $\Z/27\Z$\\
\bottomrule
\end{tabular}
\end{center}

\begin{proof}
If $a,h\ne0$ and $ah=0$, then $aR\subseteq\ann(h)$, so $V$ implies
$U$. Both $aR$ and $\ann(a)$ have at least three elements, since
they contain $0,\pm a$ and $0,\pm h$, respectively. As the fibres
of multiplication by $a$ all have the same size over its image,
$|R|=|aR|\cdot|\ann(a)|$. If $U$ is absent, so is $V$, hence both factors are
three, and order nine conversely forces both factors to be three
for every such $a$.

Suppose $V$ is absent and $ac\ne0$ for zero divisors $a,c$.
Then $aR=\{0,\pm a\}$ and $cR=\{0,\pm c\}$. Thus $ac=\pm a=\pm c$
and $a^2=\pm a$. One of $\pm a$ is a nontrivial idempotent $e$.
Both $e$ and $1-e$ are nonzero and annihilate each other.
Since both $eR$ and $(1-e)R$ have order three, their direct product
$R$ is isomorphic to $\F_3\times\F_3$.

If instead all zero-divisor products vanish, then
$\zd(R)=\ann(a)$ for every nonzero zero divisor $a$. This ideal is
prime since regular elements are closed under multiplication.
The domain $K$ has the cardinality of $aR$ by the additive isomorphism
theorem. Thus $V$ occurs in this case exactly when $|K|>3$.
This gives all cases, including infinite rings.

There are $1\,153\cdot52=59\,956$ ordered profiles. Each of $A,B_1,B_2$
has trivial symmetry on its five cells and is inequivalent to its
transpose, giving $2\cdot5!=240$ profiles each. For $U,V$ the counts
are $2\cdot5=10$ and $2\binom52=20$. Subtraction yields the table.
\end{proof}

\noindent
\paragraph{Consequences for the prime-square pair.}
For each odd prime, the only distinguishing five-cell patterns up to
symmetry are $A$ in $R_p$ and $B_1,B_2$ in $S_p$. At $p=3$ both
tables omit both one-row types. For $p\ge5$ both tables admit them.
The resulting counts are
\begin{center}
\begin{tabular}{lrrr}
\toprule
Prime & Both tables & $R_p$ only & $S_p$ only\\\midrule
$p=3$ & $59\,206$ & $240$ & $480$\\
$p\ge5$ & $59\,236$ & $240$ & $480$\\
\bottomrule
\end{tabular}
\end{center}
\noindent
In particular the order-$121$ case has $59\,236$ shared profiles.
These counts give no sampling probabilities, since different profiles
can have different numbers of realisations in the same table.

\newpage
\appendix
\section{Reproducing the finite construction}
Run this as a Python 3 script. It prints a JSON list of $2\,044$ witnesses.
Each record gives the case, the three words and the two lists of input pairs
in label order. The order of the search affects speed only.
{\fontsize{9.5}{10.4}\selectfont
\begin{verbatim}
from itertools import product, permutations
import json

def canon(w, p):
    d = {}
    return ''.join(str(d.setdefault(w[i],len(d))) for i in p)

def orbit(*words):
    for p in permutations(range(5)):
        a,b,*rest = (canon(w,p) for w in words)
        yield (a,b,*rest)
        yield (b,a,*rest)

def build(r,c,v,split):
    D = list(product((0,1,-1),repeat=2))
    D.sort(key=lambda x: (x==(0,0),sum(map(abs,x))))
    order = sorted(range(5),key=lambda i:
        -2*(r.count(r[i])+c.count(c[i]))-v.count(v[i]))
    R,C,V = {},{},{}
    def visit(k):
        if k==5:
            return [[B[str(i)] for i in range(len(B))] for B in (R,C)]
        i = order[k]
        s,t,u = r[i],c[i],v[i]
        for a,b in ([R[s]] if s in R else D):
            if s not in R and (a,b) in R.values(): continue
            for x,y in ([C[t]] if t in C else D):
                if t not in C and (x,y) in C.values(): continue
                z = a*x, (b*y if split else a*y+b*x)
                if u in V and V[u]!=z: continue
                if any(w!=u and (z==q or
                    (z[0]==q[0] and abs(z[1]-q[1])==3))
                    for w,q in V.items()): continue
                added = [(B,j) for B,j in ((R,s),(C,t),(V,u)) if j not in B]
                R[s],C[t],V[u] = (a,b),(x,y),z
                ans = visit(k+1)
                if ans: return ans
                for B,j in added: del B[j]
    return visit(0)

P = {canon(w,range(5)) for w in product('01234',repeat=5)}
S = {min(orbit(r,c)) for r,c in product(P,repeat=2) if len(set(zip(r,c)))==5}
stars = set(orbit('00000','01234','00001')) | set(orbit('00000','01234','00123'))
A = set(orbit('00011','01201','00101'))
B = set(orbit('00011','01201','01001')) | set(orbit('00012','01201','01001'))
out = []
for split in (False,True):
    for (r,c),v in product(sorted(S),sorted(P)):
        if (r,c,v) in stars | (A if split else B): continue
        ans = build(r,c,v,split)
        if not ans: raise ValueError((r,c,v,split))
        out.append(['split' if split else 'nil',r,c,v,*ans])
print(json.dumps(out,separators=(',',':')))
\end{verbatim}
}

\newpage
\section{Checking the result independently}
The evidence needed from the search is entirely positive. To verify a
record, check that the row list has one distinct pair in $D$ per row
label and likewise for columns. Form the five integer product pairs
using the appropriate line of the table in the proof of
Theorem~\ref{class}. For every two cells, equal output labels must
give identical pairs. For different labels apply the signed-power-of-two
test to the difference. In the nonreduced case test the first nonzero
coordinate, and in the reduced case either coordinate suffices.

For the coverage check, generate all triples of partitions of five positions
independently, discarding triples with repeated addresses. Expand each
verified assignment under all $120$ orderings and both orientations,
renaming all three words after each change. The resulting sets are
exactly the complements of the indicated omissions below.
\begin{center}\small
\begin{tabular}{lrrl}
\toprule
Construction & Records & Ordered profiles & Omitted orbits\\
\midrule
Nonreduced & $1\,021$ & $59\,446$ & $B_1,B_2,U,V$\\
Reduced & $1\,023$ & $59\,686$ & $A,U,V$\\
Intersection & & $59\,206$ & $A,B_1,B_2,U,V$\\
\bottomrule
\end{tabular}
\end{center}
\noindent
The accompanying \texttt{verify.py} performs these checks without
calling the search. As a cross-check, direct evaluation on all
$\binom{81}{5}=25\,621\,596$ five-cell subsets of each of $R_3$ and $S_3$
gives exactly the first and second sets, respectively.

\paragraph{Provenance and use of AI.}
An earlier AI-assisted study of the two tables of order $121$ supplied
the motivating question, the five-cell witnesses and the finite
classification in that case. OpenAI Codex was used to develop the
general ring statements and proofs, design and check the finite
constructions, search the literature, and draft this manuscript.

\end{document}